\documentclass[10pt]{amsart}

\usepackage[centertags]{amsmath}
\usepackage{amsfonts}
\usepackage{amssymb}
\usepackage{amsthm}
\usepackage[bookmarks=true,hyperindex,pdftex,colorlinks,citecolor=red, linkcolor=blue]{hyperref}
\usepackage{tikz}
\usepackage{tikz-cd}
\usepackage[normalem]{ulem}
\usepackage[shortlabels]{enumitem} 
\usepackage{marginnote}
\usepackage[all]{xy}
\usepackage[dvipsnames]{xcolor}
\usepackage{bm}
\usepackage{cancel}

\numberwithin{equation}{section}

\newcommand{\Id}{\operatorname{Id}}

\newcommand{\vertiii}[1]{{\left\vert\kern-0.25ex\left\vert\kern-0.25ex\left\vert #1 
		\right\vert\kern-0.25ex\right\vert\kern-0.25ex\right\vert}}

\newcommand{\N}{\mathbb{N}}

\newcommand{\E}{\mathbb{E}}

\newcommand{\Real}{\mathbb R}
\newcommand{\ds}{\displaystyle}

\newcommand{\abs}[1]{\left\vert#1\right\vert}
\newcommand{\set}[1]{\left\{#1\right\}}

\newcommand\restr[2]{{
		\left.\kern-\nulldelimiterspace 
		#1 
		\littletaller 
		\right|_{#2} 
}}
\newcommand{\littletaller}{\mathchoice{\vphantom{\big|}}{}{}{}}

\definecolor{egraf}{rgb}{0.2,0.4,0}

\newcommand{\norm}[1]{\left\Vert#1\right\Vert}
\newcommand{\duality}[1]{\left\langle#1\right\rangle}
\newcommand{\clco}{\mathop{\overline{\mathrm{co}}}\nolimits}

\newcommand{\csp}[1]{\overline{\mathrm{span}}^{#1}}

\newcommand{\Lip}{{\mathrm{Lip}}}

\newcommand{\F}{\mathcal{F}}              
\newcommand{\Fin}{\mathrm{Fin}}
\newcommand{\LipAP}{\mathrm{Lip\text{-}AP}_{\tau_\gamma}}
\newcommand{\LipCAP}{\mathrm{Lip\text{-}CAP}_{\tau_\gamma}}

\newcommand{\eps}{\varepsilon}

\def\<{\langle}
\def\>{\rangle}

\theoremstyle{plain}
\newtheorem{thm}{Theorem}[section]
\newtheorem{introthm}{Theorem}

\newtheorem{introcor}[introthm]{Corollary}
\newcommand{\restatedname}{}
\newtheorem*{restatedthm}{\restatedname}
\newenvironment{restated}[1]{\renewcommand{\restatedname}{#1}\begin{restatedthm}}{\end{restatedthm}}
\newtheorem{theorem}[thm]{Theorem}

\newtheorem{corollary}[thm]{Corollary}

\newtheorem{lemma}[thm]{Lemma}

\newtheorem{fact}[thm]{Fact}

\theoremstyle{definition}

\newtheorem{remark}[thm]{Remark}

\newtheorem{example}[thm]{Example}

\author[M. Jung]{Mingu Jung}
\address[M. Jung]{Department of Mathematics \& Research Institute for Natural Sciences, Hanyang University, 04763 Seoul, Republic of Korea}
\email{mingujung@hanyang.ac.kr}

\begin{document}
	\title[Approximation properties and Lipschitz-free spaces]{Approximation properties of Banach spaces and their Lipschitz-free spaces}


	
\begin{abstract}
We prove that a real Banach space $X$ has the approximation property (AP) if and only if its Lipschitz-free space $\F(X)$ does. The same equivalence holds for the compact approximation property (CAP) and, for each $\lambda\geq1$, for the $\lambda$-bounded CAP. Consequently, the AP, the CAP, and the bounded CAP are invariant under bi-Lipschitz equivalence of real Banach spaces. The AP equivalence complements the theorem of Godefroy and Kalton on the bounded approximation property. Its proof uses the continuity of $T\mapsto\widehat{T}$ for uniform convergence on compact sets without a uniform bound on the norms of the linear operators $T$. For the CAP, we consider a Lipschitz map $f\colon M\to Y$ from a pointed metric space to a real Banach space with $f(0)=0$. We prove that if the set of slopes of $f$ is relatively compact, then the induced operator $\widehat{f}\colon\F(M)\to\F(Y)$ is the limit, uniformly on compact sets, of a sequence of compact operators of norm at most $\Lip(f)$. Finally, approximation of the identity in a topology introduced by Jim\'enez-Vargas characterizes the AP when the approximating Lipschitz maps have finite-dimensional range, and the CAP when they have relatively compact sets of slopes.
\end{abstract}

\maketitle

\section{Introduction}

All Banach spaces in this paper are real. A Banach space $X$ has the \emph{approximation property} (AP, for short) if for every compact set $K\subseteq X$ and every $\eps>0$ there is a bounded finite-rank operator $T\colon X\to X$ such that $\norm{Tx-x}\leq \eps$ for every $x\in K$. If, in addition, $T$ can always be chosen with $\norm{T}\leq\lambda$ for a fixed $\lambda\geq 1$, then $X$ has the \emph{$\lambda$-bounded approximation property} ($\lambda$-BAP), and the $1$-BAP is called the \emph{metric approximation property} (MAP).

For a pointed metric space $M$, we denote by $\F(M)$ its \emph{Lipschitz-free space}. A Banach space $X$ is always regarded as a pointed metric space with base point $0$. Godefroy and Kalton proved in \cite[Theorem 5.3]{GK} that a Banach space $X$ has the $\lambda$-BAP if and only if $\F(X)$ has the $\lambda$-BAP. On the other hand, if $X$ is separable, then $X$ is isometric to a $1$-complemented subspace of $\F(X)$ by \cite[Theorem 3.1]{GK}, so $\F(X)$ fails the AP whenever $X$ does; see also the introduction of \cite{GO}. For arbitrary Banach spaces, the implication ``$\F(X)$ has the AP $\implies$ $X$ has the AP'' was proved by Kim and the author \cite[Corollary 3.7]{JK}. As far as we are aware, it is not known whether the AP of $X$ implies the AP of $\F(X)$. Our first result establishes this implication.

\begin{introthm}\label{thm:mainA}
Let $X$ be a Banach space. Then $X$ has the approximation property if and only if $\F(X)$ has the approximation property.
\end{introthm}

If a Banach space $X$ has the approximation property and fails the bounded approximation property, then $\F(X)$ has the approximation property by Theorem~\ref{thm:mainA} and fails the bounded approximation property by \cite[Theorem 5.3]{GK}. Banach spaces with the AP and without the BAP exist by a theorem of Figiel and Johnson \cite{FJ}. For metric spaces, examples of this kind were recently obtained by Smith: there exist countable complete discrete metric spaces $M$ such that $\F(M)$ has the AP and fails the BAP \cite[Theorem 1.3]{Smith}.

The proof of the Godefroy--Kalton theorem on the $\lambda$-BAP \cite[Theorem 5.3]{GK} uses the uniform bound $\norm{T_\alpha}\leq \lambda$ to pass from the convergence $\widehat{T}_\alpha \delta(x)\to\delta(x)$ on the linearly dense set $\delta(X)$ to pointwise convergence on $\F(X)$. Without a uniform bound this step is not available. We use the description of compact subsets of $\F(X)$ by weighted molecules due to Jim\'enez-Vargas \cite[Lemma 4.2]{JV} (see Lemma~\ref{lem:JV}). The corresponding weighted directions form a null sequence in $X$. Linearity allows us to control the tail of the sequence of weighted molecules by uniform convergence on these directions (Lemma~\ref{lem:continuity}).

In the second part of this paper, we turn to the compact approximation property. Recall that a Banach space $X$ has the \emph{compact approximation property} (CAP, for short) if the condition in the definition of the AP holds with compact operators in place of finite-rank operators. The \emph{$\lambda$-bounded compact approximation property} is defined analogously. We say that $X$ has the \emph{bounded compact approximation property} (BCAP) if it has the $\lambda$-bounded compact approximation property for some $\lambda\geq 1$. 

It was observed in \cite[Remark 3.8]{JK} that $X$ has the CAP whenever $\F(X)$ does, and the analogous statement for the $\lambda$-bounded CAP follows from \cite[Proposition 3.2]{CJ}. To the best of our knowledge, it is not known whether the CAP or the $\lambda$-bounded CAP passes from $X$ to $\F(X)$. The argument for the AP does not apply directly. When $T$ has finite rank, $\widehat{T}$ factors through $\F(E)$ for a finite-dimensional space $E$, and $\F(E)$ has the MAP, whereas for a compact operator $T$ no such factorization is available. Moreover, $\widehat{T}$ is in general not compact, even when $T$ has rank one, as the identity on $\Real$ shows. 

We prove that both properties do pass from $X$ to $\F(X)$ (Corollary~\ref{cor:mainD}). The key step is our second main result, which gives a compact approximation of $\widehat{f}$ for every Lipschitz map $f$ whose set of slopes is relatively compact. In particular, it applies to every compact linear operator $T\colon X\to Y$, since all its slopes belong to $T(B_X)$. We write $\Lip(f)$ for the Lipschitz constant of $f$.

\begin{introthm}\label{thm:mainC}
Let $(M,d)$ be a pointed metric space, let $Y$ be a Banach space, and let $f\colon M\to Y$ be a Lipschitz map with $f(0)=0$. Suppose that the set of slopes
\[
\set{\frac{f(x)-f(y)}{d(x,y)}\colon x,y\in M,\ x\neq y}
\]
is relatively compact in $Y$. Then there is a sequence $(A_n)_{n=1}^\infty$ of compact operators from $\F(M)$ into $\F(Y)$ such that $\norm{A_n}\leq\Lip(f)$ for every $n\in\N$ and $A_n\to\widehat{f}$ uniformly on compact subsets of $\F(M)$.
\end{introthm}

The proof of Theorem~\ref{thm:mainC} relies on the following result on Lipschitz maps between Banach spaces, which may be of independent interest. Given a compact set of directions, we uniformly approximate the original map by a Lipschitz map whose difference quotients in those directions form a relatively compact set whenever the base points range over a compact set.

\begin{introthm}\label{lem:slopes}
Let $Y$ and $W$ be Banach spaces, let $\varphi\colon Y\to W$ be a Lipschitz map with $\varphi(0)=0$, let $D\subseteq Y$ be a nonempty compact set, and let $\eta>0$. Then there is a Lipschitz map $H\colon Y\to W$ with $H(0)=0$ and $\Lip(H)\leq\Lip(\varphi)$ satisfying the following conditions.
\begin{enumerate}[\rm (a)]
\itemsep0.25em
\item $\norm{H(p)-\varphi(p)}\leq2\Lip(\varphi)\,\eta$ for every $p\in Y$.
\item For every compact set $C\subseteq Y$, the set
\[
\set{\frac{H(p+tv)-H(p)}{t}\colon p\in C,\ v\in D,\ 0<t\leq1}
\]
is relatively compact in $W$.
\end{enumerate}
\end{introthm}

The proof of Theorem~\ref{lem:slopes} is based on a cube average of the map $\varphi$, inspired by the lifting construction of Godefroy and Kalton \cite[Proof of Theorem 3.1]{GK}.

Combining Theorem~\ref{thm:mainC} with the continuity of the linearization map $T\mapsto\widehat{T}$ with respect to uniform convergence on compact sets (Lemma~\ref{lem:continuity}), we obtain the following.

\begin{introcor}\label{cor:mainD}
Let $X$ be a Banach space. Then $X$ has the compact approximation property if and only if $\F(X)$ has the compact approximation property. Moreover, for every $\lambda\geq1$, $X$ has the $\lambda$-bounded compact approximation property if and only if $\F(X)$ has the $\lambda$-bounded compact approximation property.
\end{introcor}

Godefroy and Kalton proved that the BAP is invariant under bi-Lipschitz equivalence \cite[Theorem 5.4]{GK}. As a consequence of Theorem~\ref{thm:mainA} and Corollary~\ref{cor:mainD}, we obtain the corresponding invariance results for the AP, the CAP, and the BCAP, which are new to the best of our knowledge.

\begin{introcor}\label{cor:bilipschitz}
The AP, the CAP, and the BCAP are invariant under bi-Lipschitz equivalence of Banach spaces.
\end{introcor}

Finally, in Section~\ref{sec:gamma} we characterize the AP and the CAP in terms of Lipschitz maps. The identity map on any Banach space $X$ can be approximated, uniformly on compact sets, by Lipschitz maps with finite-dimensional range (see \cite[Proof of Proposition 3.4(iii)]{G20}), so this mode of approximation does not detect the AP. We consider instead a finer topology $\tau_\gamma$ on spaces of Lipschitz maps, introduced by Jim\'enez-Vargas \cite{JV}, and show that the identity map on $X$ can be approximated in $\tau_\gamma$ by Lipschitz maps with finite-dimensional range (respectively, with relatively compact sets of slopes) if and only if $X$ has the AP (respectively, the CAP); see Theorem~\ref{thm:gamma-identity}. On bounded sets of Lipschitz maps, $\tau_\gamma$ coincides with the topology of uniform convergence on compact sets, and we recover the known characterizations of the bounded versions of these properties (Corollary~\ref{cor:gamma-bounded}).

\section{Preliminaries}\label{sec:prelim}

Given a Banach space $X$, we write $B_X$ for its closed unit ball and $S_X$ for its unit sphere. Given Banach spaces $X$ and $Y$, we write $\mathcal{L}(X,Y)$ for the space of bounded linear operators from $X$ into $Y$, and $\mathcal{L}(X)=\mathcal{L}(X,X)$. We denote by $\tau_c$ the topology on $\mathcal{L}(X,Y)$ of uniform convergence on compact subsets of $X$; thus a net $(T_\alpha)$ in $\mathcal{L}(X,Y)$ converges to $T$ in $\tau_c$ if and only if 
\[
\sup_{x\in K}\norm{T_\alpha x-Tx}\to 0 \quad \text{for every compact set } K\subseteq X.
\]
Hence $X$ has the AP if and only if there is a net of finite-rank operators in $\mathcal{L}(X)$ converging to $\Id_X$ in $\tau_c$.

Let $M$ be a pointed metric space with base point $0$ and metric $d$. Given another metric space $(N,\rho)$, the \emph{Lipschitz constant} of a map $f\colon M\to N$ is
\[
\Lip(f)=\sup\set{\frac{\rho(f(x),f(y))}{d(x,y)}\colon x,y\in M,\ x\neq y},
\]
and $f$ is said to be \emph{Lipschitz} if $\Lip(f)<\infty$. We denote by $\Lip_0(M)$ the Banach space of all real-valued Lipschitz functions on $M$ vanishing at $0$, endowed with the norm $\norm{f}=\Lip(f)$, and by $\delta\colon M\to \Lip_0(M)^*$ the isometric embedding given by $\duality{f,\delta(x)}=f(x)$. When several spaces are involved, we write $\delta_M$ for this embedding. The Lipschitz-free space over $M$ is $\F(M)=\csp{}\,\delta(M)\subseteq \Lip_0(M)^*$, and $\F(M)^*=\Lip_0(M)$. For $x\neq y$ in $M$, the \emph{molecule} $m_{x,y}$ is 
\[
m_{x,y}=\frac{\delta(x)-\delta(y)}{d(x,y)} \in S_{\F(M)}.
\]
Recall that $\norm{\delta(x)-\delta(y)}=d(x,y)$ for all $x,y\in M$. If $N$ is another pointed metric space and $f\colon M\to N$ is a Lipschitz map with $f(0)=0$, then there is a unique bounded linear operator $\widehat{f}\colon \F(M)\to\F(N)$ such that $\widehat{f}\circ\delta_M=\delta_N\circ f$, and $\Vert \widehat{f}\Vert=\Lip(f)$. In other words, $\widehat{f}$ is the unique bounded linear operator making the following diagram commute:
\[
\begin{tikzcd}[column sep=large, row sep=large]
\F(M) \arrow[r, "\widehat{f}"] & \F(N) \\
M \arrow[u, "\delta_M"] \arrow[r, "f"'] & N \arrow[u, "\delta_N"']
\end{tikzcd}
\]
The operator $\widehat{f}$ is called the \emph{linearization} of $f$. If $f\colon M\to N$ and $g\colon N\to P$ are such maps, then $\widehat{g\circ f}=\widehat{g}\circ\widehat{f}$. Similarly, if $Z$ is a Banach space and $g\colon M\to Z$ is a Lipschitz map with $g(0)=0$, then there is a unique bounded linear operator $L_g\colon\F(M)\to Z$ such that $L_g\circ\delta_M=g$, and $\norm{L_g}=\Lip(g)$. Note that $\widehat{f}=L_{\delta_N\circ f}$. We denote by $\Lip_0(M,Z)$ the Banach space of all Lipschitz maps $g\colon M\to Z$ with $g(0)=0$, endowed with the norm $\norm{g}=\Lip(g)$. Thus the map $g\mapsto L_g$ is a linear isometry from $\Lip_0(M,Z)$ onto $\mathcal{L}(\F(M),Z)$, whose inverse is given by $R\mapsto R\circ\delta_M$.

We recall two facts about Lipschitz-free spaces.

\begin{fact}[{\cite[Proposition 5.1]{GK}}]\label{fact:finite-dim}
If $E$ is a finite-dimensional Banach space, then $\F(E)$ has the metric approximation property. In particular, $\F(E)$ has the approximation property.
\end{fact}

Given a pointed metric space $M$, a Banach space $Z$ and $g\in\Lip_0(M,Z)$, we denote by
\[
\operatorname{slope}(g)=\set{\frac{g(x)-g(y)}{d(x,y)}\colon x,y\in M,\ x\neq y}
\]
the set of slopes of $g$.

\begin{fact}[{\cite[Propositions 2.1 and 2.4]{JSV}}]\label{fact:Lg-compact}
Let $M$ be a pointed metric space, let $Z$ be a Banach space, and let $g\in\Lip_0(M,Z)$.
\begin{enumerate}[\rm (a)]
\itemsep0.25em
\item $L_g$ has finite rank if and only if the linear span of $g(M)$ is finite-dimensional.
\item $L_g$ is compact if and only if $\operatorname{slope}(g)$ is relatively compact in $Z$.
\end{enumerate}
\end{fact}

We shall also use the following two standard facts. We include a short argument for the first one for the reader's convenience.

\begin{fact}\label{fact:compact}
Let $Z$ be a Banach space and let $K\subseteq Z$ be compact. Then there is a sequence $(z_n)_{n=1}^\infty$ in $Z$ with $\norm{z_n}\to 0$ such that 
\[
K\subseteq\set{\sum_{n=1}^\infty \lambda_n z_n \colon (\lambda_n)_{n=1}^\infty \in B_{\ell_1}}.
\]
\end{fact}

\begin{proof}
By a classical result of Grothendieck (see, e.g., \cite[Proposition 1.e.2]{LT}), there is a null sequence $(z_n)$ in $Z$ with $K\subseteq\clco\set{z_n\colon n\in\N}$. Define $V\colon\ell_1\to Z$ by $V(\lambda)=\sum_n\lambda_n z_n$. Since $(z_n)$ is null, the operator $S\colon Z^*\to c_0$, $S(z^*)=(z^*(z_n))_n$, is well defined and bounded. Its adjoint $S^*\colon\ell_1=c_0^*\to Z^{**}$ satisfies $(S^*\lambda)(z^*)=\sum_n\lambda_n z^*(z_n)=z^*(V\lambda)$ for all $\lambda\in\ell_1$ and $z^*\in Z^*$. Since $S^*$ is weak-star-to-weak-star continuous, the operator $V$ is weak-star-to-weak continuous. So, $V(B_{\ell_1})$ is a weakly compact convex set containing every $z_n$. In particular, it is norm closed and convex, and therefore it contains $\clco\set{z_n\colon n\in\N}$.
\end{proof}

\begin{fact}[{\cite[Lemma 2.1]{AP}}]\label{fact:molecules}
Let $M$ be a pointed metric space, $\mu\in\F(M)$ and $\eps>0$. Then there are molecules $(m_k)_{k=1}^\infty$ in $\F(M)$ and $(a_k)_{k=1}^\infty\in\ell_1$ such that 
\[
\mu=\sum_{k=1}^\infty a_k m_k \quad\text{and}\quad \sum_{k=1}^\infty\abs{a_k}\leq \norm{\mu}+\eps.
\]
\end{fact}

We shall also need the following elementary observation on summable sequences.

\begin{lemma}\label{lem:weights}
Let $(a_k)_{k=1}^\infty\in\ell_1$ and $s=\sum_{k=1}^\infty\abs{a_k}$. Then there is a nondecreasing sequence $(\rho_k)_{k=1}^\infty$ in $[1,\infty)$ with $\rho_k\to\infty$ and
\[
\sum_{k=1}^\infty \abs{a_k}\rho_k\leq 2s.
\]
\end{lemma}

\begin{proof}
If $s=0$, take $\rho_k=k$. Otherwise, choose integers $0=k_0<k_1<k_2<\cdots$ such that $\sum_{k>k_j}\abs{a_k}\leq 4^{-j}s$ for every $j\geq 1$, and put $\rho_k=2^j$ whenever $k_j<k\leq k_{j+1}$, $j\geq 0$. Then
\[
\sum_{k=1}^\infty\abs{a_k}\rho_k\leq s+\sum_{j=1}^\infty 2^j\sum_{k>k_j}\abs{a_k}\leq s+\sum_{j=1}^\infty 2^{-j}s=2s. \qedhere
\]
\end{proof}

Combining these, we obtain the following description of compact subsets of Lipschitz-free spaces, which is due to Jim\'enez-Vargas \cite[Lemma 4.2]{JV}. Since it is stated in \cite{JV} without proof, we include a proof for completeness.

\begin{lemma}[{\cite[Lemma 4.2]{JV}}]\label{lem:JV}
Let $M$ be a pointed metric space with at least two points and let $K\subseteq\F(M)$ be compact. Then there are a null sequence $(a_j)_{j=1}^\infty$ of positive numbers and a sequence $(m_j)_{j=1}^\infty$ of molecules in $\F(M)$ such that
\[
K\subseteq\set{\sum_{j=1}^\infty\theta_ja_jm_j\colon(\theta_j)_{j=1}^\infty\in B_{\ell_1}}.
\]
In particular, for every Banach space $Z$ and every $R\in\mathcal{L}(\F(M),Z)$,
\[
\sup_{\nu\in K}\norm{R\nu}\leq\sup_{j\in\N}a_j\norm{Rm_j}.
\]
\end{lemma}

\begin{proof}
\textbf{Step 1.} By Fact~\ref{fact:compact}, there is a null sequence $(\mu_n)_{n=1}^\infty$ in $\F(M)$ such that every $\nu\in K$ can be written as 
\begin{equation}\label{eq:nu-expression}
    \nu=\sum_n\gamma_n\mu_n \quad \text{with} \quad \sum_n\abs{\gamma_n}\leq1.
\end{equation}

\textbf{Step 2.} By Fact~\ref{fact:molecules}, for each $n\in\N$ there are molecules $m_{n,k}$ in $\F(M)$ and scalars $b_{n,k}$, $k\in\N$, such that
\[
\mu_n=\sum_{k=1}^\infty b_{n,k}\,m_{n,k} \quad\text{and}\quad s_n:=\sum_{k=1}^\infty\abs{b_{n,k}}\leq\norm{\mu_n}+\frac1n.
\]
In particular, $s_n\to0$.

For each $n$, apply Lemma~\ref{lem:weights} to obtain a nondecreasing sequence $(\rho_{n,k})_k$ in $[1,\infty)$ with $\rho_{n,k}\to\infty$ as $k\to\infty$ and $\sum_k\abs{b_{n,k}}\rho_{n,k}\leq2s_n$. Define
\[
t_n=s_n+\frac1n>0 \quad \text{and} \quad \lambda_{n,k}=\frac{\rho_{n,k}}{\sqrt{t_n}} \qquad (n,k\in\N).
\]
Note that $t_n\to0$. Moreover, for every $n\in\N$,
\begin{equation}\label{eq:JV-weights}
\sum_{k=1}^\infty\abs{b_{n,k}}\lambda_{n,k}\leq\frac{2s_n}{\sqrt{t_n}}\leq2\sqrt{t_n}\leq C:=2\sup_{i\in\N}\sqrt{t_i}<\infty.
\end{equation}
Furthermore, for every $r>0$ the set $\set{(n,k)\in\N\times\N\colon\lambda_{n,k}\leq r}$ is finite: if $\lambda_{n,k}\leq r$ then $t_n\geq r^{-2}$, which holds only for finitely many $n$, and for each such $n$ we have $\rho_{n,k}\leq r\sqrt{t_n}$ only for finitely many $k$. Fix an enumeration $j\mapsto(n(j),k(j))$ of $\N\times\N$ and put
\[
a_j=\frac{C}{\lambda_{n(j),k(j)}} \quad\text{and}\quad m_j=m_{n(j),k(j)} \qquad (j\in\N).
\]
Then $(a_j)_{j=1}^\infty$ is a null sequence of positive numbers.

\textbf{Step 3.} Let $\nu\in K$ and write $\nu=\sum_n\gamma_n\mu_n$ as in \eqref{eq:nu-expression}. Then
\[
\nu=\sum_{n=1}^\infty\sum_{k=1}^\infty\gamma_n\,\frac{b_{n,k}\lambda_{n,k}}{C}\cdot\frac{C}{\lambda_{n,k}}\,m_{n,k},
\]
and, by \eqref{eq:JV-weights},
\[
\sum_{n=1}^\infty\sum_{k=1}^\infty\abs{\gamma_n}\frac{\abs{b_{n,k}}\lambda_{n,k}}{C}\leq\sum_{n=1}^\infty\abs{\gamma_n}\leq1.
\]
Since the vectors $(C/\lambda_{n,k})m_{n,k}$ are uniformly bounded, the double series converges absolutely. Hence $\nu=\sum_{j=1}^\infty\theta_ja_jm_j$ with $\theta_j=\gamma_{n(j)}b_{n(j),k(j)}\lambda_{n(j),k(j)}/C$, and $(\theta_j)_{j=1}^\infty\in B_{\ell_1}$. Finally, for such $\nu$ and every $R\in\mathcal{L}(\F(M),Z)$,
\[
\norm{R\nu}\leq\sum_{j=1}^\infty\abs{\theta_j}\,a_j\norm{Rm_j}\leq\sup_{j\in\N}a_j\norm{Rm_j}. \qedhere
\]
\end{proof}

\section{Continuity of the linearization map and proof of Theorem~\ref{thm:mainA}}\label{sec:proof}

In this section we show that the linearization map $T\mapsto\widehat{T}$ is continuous with respect to the topologies $\tau_c$ (Lemma~\ref{lem:continuity}), and we deduce Theorem~\ref{thm:mainA}. For $x\neq y$ in a Banach space $X$, we write
\[
u_{x,y}=\frac{x-y}{\norm{x-y}}\in S_X
\]
for the direction of the molecule $m_{x,y}$. We begin with two elementary estimates on molecules; the second one is where the linearity of the operators is used.

\begin{lemma}\label{lem:two-bounds}
Let $X$ and $Y$ be Banach spaces, $T,S\in\mathcal{L}(X,Y)$ and $x\neq y$ in $X$. Then
\begin{enumerate}[\rm (a)]
\itemsep0.25em
\item $\ds \Vert(\widehat{T}-\widehat{S}) (m_{x,y})\Vert\leq\frac{\norm{Tx-Sx}+\norm{Ty-Sy}}{\norm{x-y}}$;
\item $\ds \Vert(\widehat{T}-\widehat{S}) (m_{x,y}) \Vert\leq 2\norm{S}+\norm{(T-S) (u_{x,y})}$.
\end{enumerate}
\end{lemma}

\begin{proof}
    (a) follows at once from the fact that $\delta_Y$ is an isometry. For (b), note that, by the linearity of $T$, 
    \[
    \Vert\widehat{T}m_{x,y}\Vert=\norm{Tu_{x,y}}\leq\norm{S}+\norm{(T-S)(u_{x,y})};
    \] hence $\Vert(\widehat{T}-\widehat{S})(m_{x,y})\Vert\leq2\norm{S}+\norm{(T-S)(u_{x,y})}$.
\end{proof}

\begin{lemma}\label{lem:continuity}
Let $X$ and $Y$ be Banach spaces. Then the linearization map $T\mapsto\widehat{T}$ from $(\mathcal{L}(X,Y),\tau_c)$ into $(\mathcal{L}(\F(X),\F(Y)),\tau_c)$ is continuous.
\end{lemma}

We stress that the continuity holds on the whole space $\mathcal{L}(X,Y)$ and not only on its bounded subsets; that is, no bound on the norms is assumed for nets converging in $\tau_c$. Note also that the map $T\mapsto\widehat{T}$ is not linear.

\begin{proof}
Suppose $X\neq\{0\}$, the other case being trivial. Let $T_\alpha\to S$ in $\tau_c$ and put $R_\alpha=\widehat{T}_\alpha-\widehat{S}$. Given a compact set $K\subseteq\F(X)$, Lemma~\ref{lem:JV} gives a null sequence $(a_n)$ of positive numbers and molecules $m_n=m_{x_n,y_n}$ such that
\[
\sup_{\mu\in K}\norm{R_\alpha\mu}\leq\sup_{n\in\N}a_n\norm{R_\alpha m_n}.
\]

Write $u_n=u_{x_n,y_n}$. Since $a_nu_n\to0$, the set $D=\{0\}\cup\{a_nu_n:n\in\N\}$ is compact in $X$. For every $N\in\N$, Lemma~\ref{lem:two-bounds}(b) and the linearity of $T_\alpha-S$ give
\[
\sup_{n>N}a_n\norm{R_\alpha m_n}
\leq 2\norm{S}\sup_{n>N}a_n+\sup_{z\in D}\norm{(T_\alpha-S)z}.
\]
Given $\eps>0$, choose $N$ so that the first term is less than $\eps/2$. The second term tends to zero by uniform convergence on $D$. For each $n\leq N$, Lemma~\ref{lem:two-bounds}(a) gives that 
\[
\norm{R_\alpha m_n}\leq\frac{\norm{T_\alpha x_n-Sx_n}+\norm{T_\alpha y_n-Sy_n}}{\norm{x_n-y_n}},
\]
where the right-hand side converges to $0$ by convergence at $x_n$ and $y_n$. Thus $\sup_{n\in\N}a_n\norm{R_\alpha m_n}<\eps$ eventually, which proves uniform convergence on $K$.
\end{proof}

We are now ready to prove Theorem~\ref{thm:mainA}, which we restate for the reader's convenience.

\begin{restated}{Theorem~\ref{thm:mainA}}
Let $X$ be a Banach space. Then $X$ has the approximation property if and only if $\F(X)$ has the approximation property.
\end{restated}

\begin{proof}
If $\F(X)$ has the AP, then so does $X$ by \cite[Corollary 3.7]{JK}. We prove the converse: assume that $X$ has the AP. Let $K\subseteq\F(X)$ be compact and $\eps>0$. Since $X$ has the AP, there is a net $(T_\alpha)$ of finite-rank operators in $\mathcal{L}(X)$ converging to $\Id_X$ in $\tau_c$. By Lemma~\ref{lem:continuity} (applied with $Y=X$) and the fact that $\widehat{\Id_X}=\Id_{\F(X)}$, we can fix a finite-rank operator $T\in\mathcal{L}(X)$ such that
\[
\Vert\widehat{T}\nu-\nu\Vert\leq\eps \quad \text{for every } \nu\in K.
\]
Let $E=T(X)$, a finite-dimensional subspace of $X$, and write $T=\iota\circ T_0$, where $T_0\colon X\to E$ is $T$ with restricted codomain and $\iota\colon E\to X$ is the inclusion. Then $\widehat{T}=\widehat{\iota}\circ\widehat{T}_0$ with $\widehat{T}_0\colon\F(X)\to\F(E)$ and $\widehat{\iota}\colon\F(E)\to\F(X)$, where $\Vert\widehat{\iota}\Vert\leq 1$. In other words, the following diagram commutes:
\[
\begin{tikzcd}[column sep=large, row sep=large]
\F(X) \arrow[r, "\widehat{T}_0"] \arrow[rr, bend left=35, "\widehat{T}"] & \F(E) \arrow[r, "\widehat{\iota}"] & \F(X) \\
X \arrow[u, "\delta_X"] \arrow[r, "T_0"'] \arrow[rr, bend right=35, "T"'] & E \arrow[u, "\delta_E"] \arrow[r, "\iota"'] & X \arrow[u, "\delta_X"']
\end{tikzcd}
\]
The set $\widehat{T}_0(K)$ is a compact subset of $\F(E)$, and $\F(E)$ has the AP by Fact~\ref{fact:finite-dim}. Hence there is a finite-rank operator $R\in\mathcal{L}(\F(E))$ with $\norm{Rw-w}\leq\eps$ for every $w\in\widehat{T}_0(K)$. Then $Q=\widehat{\iota}\circ R\circ\widehat{T}_0$ is a finite-rank operator on $\F(X)$ and, for every $\nu\in K$,
\[
\norm{Q\nu-\nu}\leq\Vert\widehat{\iota}\bigl((R\circ\widehat{T}_0)\nu-\widehat{T}_0\nu\bigr)\Vert+\Vert\widehat{T}\nu-\nu\Vert\leq2\eps.
\]
This shows that $\F(X)$ has the AP.
\end{proof}

\begin{remark}\label{rem:linearity}
For a linear operator $T$, the quantity $\Vert\widehat{T}m_{x,y}\Vert=\norm{Tu_{x,y}}$ depends only on the direction $u_{x,y}$. This identity is what allows us to estimate the tail in Lemma~\ref{lem:continuity} using the compact set of weighted directions in $X$. For a Lipschitz map $f$ between metric spaces, the corresponding quantity is the slope $d(f(x),f(y))/d(x,y)$, which is not controlled by the values of $f$ on a compact set, and the analogue of Lemma~\ref{lem:continuity} fails. Indeed, even on $\Real$, uniform convergence of Lipschitz maps need not give $\tau_c$-convergence of their linearizations. For $n\geq1$, set
\[
f_n(t)=\min\{n|t|,1/n\}\quad(t\in\Real),\qquad \mu_n=\frac1n m_{1/n^2,0}\in\F(\Real).
\]
Then $f_n\to0$ uniformly on $\Real$ and $\norm{\mu_n}=1/n$. Since $f_n(1/n^2)=1/n$ and $f_n(0)=0$, we have $\Vert\widehat{f_n}\mu_n\Vert=1$ for every $n$. Hence the linearizations fail to converge uniformly to zero on the compact set $\{0\}\cup\{\mu_n:n\geq1\}$.

Accordingly, the argument of this section does not extend to Lipschitz-free spaces over general metric spaces. In that setting, the AP of $\F(M)$ may fail even when $M$ is compact: Godefroy and Ozawa \cite{GO} constructed a compact metric space $K$ such that $\F(K)$ fails the AP.
\end{remark}

\section{Slopes of Lipschitz maps and the compact approximation property}\label{sec:CAP}

In this section we prove Theorems~\ref{thm:mainC} and~\ref{lem:slopes} and Corollaries~\ref{cor:mainD} and~\ref{cor:bilipschitz}. We begin with Theorem~\ref{lem:slopes}, which is the main ingredient in the proof of Theorem~\ref{thm:mainC}.

\begin{restated}{Theorem~\ref{lem:slopes}}
Let $Y$ and $W$ be Banach spaces, let $\varphi\colon Y\to W$ be a Lipschitz map with $\varphi(0)=0$, let $D\subseteq Y$ be a nonempty compact set, and let $\eta>0$. Then there is a Lipschitz map $H\colon Y\to W$ with $H(0)=0$ and $\Lip(H)\leq\Lip(\varphi)$ satisfying the following conditions.
\begin{enumerate}[\rm (a)]
\itemsep0.25em
\item $\norm{H(p)-\varphi(p)}\leq2\Lip(\varphi)\,\eta$ for every $p\in Y$.
\item For every compact set $C\subseteq Y$, the set
\[
\set{\frac{H(p+tv)-H(p)}{t}\colon p\in C,\ v\in D,\ 0<t\leq1}
\]
is relatively compact in $W$.
\end{enumerate}
\end{restated}

\begin{proof}
We use an idea from the lifting construction of Godefroy and Kalton \cite[Proof of Theorem 3.1]{GK}, namely, we average the map $\varphi$ over a suitable compact cube. Write $L=\Lip(\varphi)$. Choose a dense sequence $(v_j)_{j=1}^\infty$ in $D$ and scalars $a_j>0$ with $\sum_{j}a_j\norm{v_j}\leq\eta$. On the countable product $[0,1]^{\N}$ endowed with the product Lebesgue measure, let $U_j$ be the coordinate variables, let $\E$ denote the expectation, and set
\[
Z=\sum_{j=1}^\infty a_jU_jv_j\colon[0,1]^{\N}\to Y.
\]
The series converges uniformly on $[0,1]^{\N}$, so $Z$ is continuous with respect to the product topology; in particular, $Z$ has compact range and $\norm{Z}\leq\eta$. Define $H\colon Y\to W$ by
\[
H(p)=\E\bigl[\varphi(p+Z)-\varphi(Z)\bigr] \qquad (p\in Y).
\]
In other words,
\begin{align*}
    H(p) &= \int_{[0,1]^{\N}} \left[ \varphi (p + Z(u) ) - \varphi (Z(u) ) \right] \, d\lambda^{\N} (u) \\ 
    &= \int_{[0,1]^{\N}} \left[ \varphi \left(p + \sum_{j=1}^\infty a_j u_jv_j \right) - \varphi \left( \sum_{j=1}^\infty a_j u_jv_j \right) \right] \, d\lambda^{\N} (u),
\end{align*}
where $\lambda^{\N}$ denotes the product Lebesgue measure on $[0,1]^{\N}$ and $u=(u_j)_{j=1}^\infty$. For each $p\in Y$, the integrand $u\mapsto\varphi(p+Z(u))-\varphi(Z(u))$ is continuous with respect to the product topology, and hence weakly measurable. Moreover, its range is compact, and in particular separable and bounded. By the Pettis measurability theorem \cite[Theorem II.1.2]{DU}, the integrand is strongly measurable, and since it is bounded, it is Bochner integrable. Thus $H$ is well defined. 
Clearly, $H(0)=0$ and $\Lip(H)\leq L$. Moreover, for every $p\in Y$,
\[
\norm{H(p)-\varphi(p)}\leq\E\norm{\varphi(p+Z)-\varphi(p)}+\E\norm{\varphi(Z)-\varphi(0)}\leq2L\,\E\norm{Z}\leq2L\eta,
\]
which gives (a).

To prove (b), fix a compact set $C\subseteq Y$, and for $t>0$ and $p,v\in Y$ write
\[
Q_t(p,v)=\frac{H(p+tv)-H(p)}{t}.
\]
We need to show that the set
\begin{equation}\label{eq:slopes-Q}
\set{Q_t(p,v)\colon p\in C,\ v\in D,\ 0<t\leq1}
\end{equation}
is relatively compact in $W$. We first consider a fixed $v_j$. Set $Z_j=Z-a_jU_jv_j$, which does not depend on the $j$-th coordinate, and write $u=(u_j,u')\in[0,1]\times[0,1]^{\N\setminus\{j\}}$. Fix $p\in Y$ and $0<t\leq1$, and for each $u'\in[0,1]^{\N\setminus\{j\}}$ set $\psi\colon\Real\to W$ by 
\[
\psi(r)=\varphi(p+Z_j(u')+rv_j) \quad (r\in\Real).
\]
Since the terms $\varphi(Z)$ cancel in $H(p+tv_j)-H(p)$, Fubini's theorem and the substitution $r=a_ju_j$ give
\begin{align}\label{eq:face}
Q_t(p,v_j) &= \frac{1}{t}\int_{[0,1]^{\N}}\bigl[\varphi\bigl(p+Z_j(u')+(a_ju_j+t)v_j\bigr)-\varphi\bigl(p+Z_j(u')+a_ju_jv_j\bigr)\bigr]\,d\lambda^{\N}(u) \nonumber \\
&= \frac{1}{t}\int_{[0,1]^{\N\setminus\{j\}}}\left[\int_0^1\bigl(\psi(t+a_ju_j)-\psi(a_ju_j)\bigr)\,du_j\right]d\lambda^{\N\setminus\{j\}}(u') \nonumber \\
&= \frac{1}{ta_j}\int_{[0,1]^{\N\setminus\{j\}}}\left[\int_0^{a_j}\bigl(\psi(t+r)-\psi(r)\bigr)\,dr\right]d\lambda^{\N\setminus\{j\}}(u').
\end{align}
Note that
\[
\int_0^{a_j}\bigl(\psi(t+r)-\psi(r)\bigr)\,dr=\int_0^t\bigl(\psi(a_j+r)-\psi(r)\bigr)\,dr,
\]
since subtracting the integrals over $[t,a_j+t]$ and $[0,a_j]$ leaves the integral over $[a_j,a_j+t]$ minus the one over $[0,t]$. Letting $r=st$, we then have
\begin{equation}\label{eq:change-of-variable}
\int_0^t\bigl(\psi(a_j+r)-\psi(r)\bigr)\,dr=t\int_0^1\bigl(\psi(a_j+st)-\psi(st)\bigr)\,ds.
\end{equation}
Combining \eqref{eq:face} with \eqref{eq:change-of-variable}, we obtain
\begin{align}\label{eq:Qt-formula}
Q_t(p,v_j) &= \frac{1}{a_j}\int_{[0,1]^{\N\setminus\{j\}}}\left[\int_0^1\bigl(\psi(a_j+st)-\psi(st)\bigr)\,ds\right]d\lambda^{\N\setminus\{j\}}(u') \nonumber \\
&= \frac{1}{a_j}\int_0^1\E\bigl[\varphi\bigl(p+Z_j+(a_j+st)v_j\bigr)-\varphi\bigl(p+Z_j+stv_j\bigr)\bigr]\,ds.
\end{align}
Since $\varphi$ is Lipschitz, the right-hand side of \eqref{eq:Qt-formula} defines a Lipschitz map of $(p,t)\in Y\times[0,1]$ into $W$, and it coincides with $Q_t(p,v_j)$ for $0<t\leq1$. Thus the set $\set{Q_t(p,v_j)\colon p\in C,\ 0<t\leq1}$ is contained in a compact subset of $W$. Moreover,
\[
\norm{Q_t(p,v)-Q_t(p,w)}\leq L\norm{v-w}
\]
uniformly in $p$ and $t$, since $\Lip(H)\leq L$. Given $\eps>0$, pick finitely many of the $v_j$ forming an $\eps$-net for $D$. Then every element of \eqref{eq:slopes-Q} is within $L\eps$ of the union of the corresponding compact sets. Hence the set \eqref{eq:slopes-Q} is totally bounded, and (b) follows.
\end{proof}

We now turn to Theorem~\ref{thm:mainC}.

\begin{restated}{Theorem~\ref{thm:mainC}}
Let $(M,d)$ be a pointed metric space, let $Y$ be a Banach space, and let $f\colon M\to Y$ be a Lipschitz map with $f(0)=0$. Suppose that the set of slopes
\[
\set{\frac{f(x)-f(y)}{d(x,y)}\colon x,y\in M,\ x\neq y}
\]
is relatively compact in $Y$. Then there is a sequence $(A_n)_{n=1}^\infty$ of compact operators from $\F(M)$ into $\F(Y)$ such that $\norm{A_n}\leq\Lip(f)$ for every $n\in\N$ and $A_n\to\widehat{f}$ uniformly on compact subsets of $\F(M)$.
\end{restated}

\begin{proof}
Let $E=\F(M)$ and $T=L_f\colon E\to Y$. By Fact~\ref{fact:Lg-compact}(b), $T$ is compact, so $D=\overline{T(B_E)}$ is compact in $Y$. We shall apply Theorem~\ref{lem:slopes}(b), which requires the base points to range over a compact subset of $Y$. Since $f(M)$ need not be bounded, we first replace $f$ by maps whose ranges are relatively compact. For $n\geq1$ define $u_n\colon M\to Y$ by
\[
u_n(x)=\frac{n}{n+d(x,0)}f(x).
\]
To control its range and slopes, write $u_n=T\circ q_n\circ\delta_M$, where $q_n(z)=nz/(n+\norm{z})$ for $z\in E$. The range of $q_n$ lies in $nB_E$, and $q_n$ is a contraction. Indeed, if $r=\norm{z}\geq s=\norm{w}$, then
\[
\norm{q_n(z)-q_n(w)}
\leq\frac{n}{n+r}\left(1+\frac{s}{n+s}\right)\norm{z-w}
\leq\norm{z-w}.
\]
Thus $u_n(M)$ is contained in the compact set $nD$. Since $q_n\circ\delta_M$ is $1$-Lipschitz, its slopes belong to $B_E$, so $\operatorname{slope}(u_n)\subseteq D$ and $\Lip(u_n)\leq\norm{T}=\Lip(f)$.

Apply Theorem~\ref{lem:slopes} to $\varphi=\delta_Y$, the direction set $D$, and $\eta=1/n$. Let $H_n\colon Y\to\F(Y)$ be the resulting map and set $A_n=L_{H_n\circ u_n}\colon\F(M)\to\F(Y)$. Then $\norm{A_n}\leq\Lip(f)$ since $\Lip(H_n)\leq1$, and the diagram below commutes.
\[
\begin{tikzcd}[column sep=large, row sep=large]
\F(M) \arrow[rr, "A_n"] & & \F(Y) \\
M \arrow[u, "\delta_M"] \arrow[r, "u_n"'] & Y \arrow[ru, "H_n"'] &
\end{tikzcd}
\]
To see that $A_n$ is compact, fix $n$ and put $C=nD$. For distinct $x,y\in M$, set $t=d(x,y)$, $p=u_n(y)$, and $v=(u_n(x)-u_n(y))/t$. Then $p,p+tv\in C$ and $v\in D$. If $0<t\leq1$, Theorem~\ref{lem:slopes}(b) shows that all the corresponding slopes
\[
\frac{H_n(u_n(x))-H_n(u_n(y))}{t}=\frac{H_n(p+tv)-H_n(p)}{t}
\]
lie in a relatively compact subset of $\F(Y)$. If $t>1$, these slopes belong to the compact set $[0,1]\bigl(H_n(C)-H_n(C)\bigr)$. Thus $\operatorname{slope}(H_n\circ u_n)$ is relatively compact and $A_n$ is compact by Fact~\ref{fact:Lg-compact}(b).

Finally, $u_n(x)\to f(x)$ for each $x\in M$, and Theorem~\ref{lem:slopes}(a) gives
\begin{align*}
\Vert A_n\delta_M(x)-\widehat{f}\delta_M(x)\Vert&\leq\norm{H_n(u_n(x))-\delta_Y(u_n(x))}+\Vert\delta_Y(u_n(x))-\widehat{f}\delta_M(x)\Vert\\
&\leq 2/n+\norm{u_n(x)-f(x)}\to0.
\end{align*}
Since $\delta_M(M)$ has dense linear span in $\F(M)$ and $\sup_n\norm{A_n}\leq\Lip(f)$, this gives pointwise convergence on $\F(M)$ and hence uniform convergence on compact sets by a finite-net argument.
\end{proof}

\begin{remark}\label{rem:Johanis}
Condition (b) of Theorem~\ref{lem:slopes} is related to uniform G\^ateaux differentiability. Recall that a map $g\colon Y\to W$ between Banach spaces is \emph{uniformly G\^ateaux differentiable} if it is G\^ateaux differentiable at every point of $Y$ and, for every $v\in Y$, the limit
\[
D_vg(p)=\lim_{t\to0}\frac{g(p+tv)-g(p)}{t}
\]
exists uniformly in $p\in Y$. Johanis \cite[p.~142]{Johanis} proved that if $Y$ is separable, then every Lipschitz map $\varphi\colon Y\to W$ can be uniformly approximated by uniformly G\^ateaux differentiable maps with Lipschitz constant at most $\Lip(\varphi)$; his proof uses convolution in countably many directions. Every Lipschitz and uniformly G\^ateaux differentiable map $g\colon Y\to W$ satisfies condition (b) for all compact sets $C,D\subseteq Y$. Indeed, for a fixed $v\in Y$, the map $D_vg$ is continuous as a uniform limit of continuous maps, so $(p,t)\mapsto(g(p+tv)-g(p))/t$ extends to a continuous map on $C\times[0,1]$, and one concludes with the net argument at the end of the proof of Theorem~\ref{lem:slopes}. Consequently, in the proof of Theorem~\ref{thm:mainC} the maps $H_n$ may alternatively be obtained by applying the theorem of Johanis to the restriction of $\delta_Y$ to the closed linear span of $f(M)$, which is separable because $\operatorname{slope}(f)$ is relatively compact, and replacing the resulting map $g$ by $g-g(0)$ so that it vanishes at $0$. Theorem~\ref{lem:slopes} requires no separability, and it gives condition (b) only for the prescribed compact set $D$ of directions, which is all we need.
\end{remark}

We now deduce Corollary~\ref{cor:mainD}.

\begin{restated}{Corollary~\ref{cor:mainD}}
Let $X$ be a Banach space. Then $X$ has the compact approximation property if and only if $\F(X)$ has the compact approximation property. Moreover, for every $\lambda\geq1$, $X$ has the $\lambda$-bounded compact approximation property if and only if $\F(X)$ has the $\lambda$-bounded compact approximation property.
\end{restated}

\begin{proof}
The implications from $\F(X)$ to $X$ follow from \cite[Remark 3.8]{JK} for the CAP and from \cite[Proposition 3.2]{CJ} for the $\lambda$-bounded CAP.

Conversely, suppose that $X$ has the CAP. Choose a net of compact operators $(T_\alpha)$ converging to $\Id_X$ in $\tau_c$. If $X$ has the $\lambda$-bounded CAP, choose the net with $\norm{T_\alpha}\leq\lambda$ for every $\alpha$. Fix a compact set $K\subseteq\F(X)$ and $\eps>0$. By Lemma~\ref{lem:continuity}, some $T=T_\alpha$ satisfies
\[
\sup_{\mu\in K}\Vert\widehat{T}\mu-\mu\Vert\leq\eps/2.
\]
Theorem~\ref{thm:mainC} gives a compact operator $A$ on $\F(X)$ with $\norm{A}\leq\norm{T}$ and
\[
\sup_{\mu\in K}\Vert A\mu-\widehat{T}\mu\Vert\leq\eps/2.
\]
Thus $\sup_{\mu\in K}\norm{A\mu-\mu}\leq\eps$, and in the bounded case $\norm{A}\leq\lambda$ as well.
\end{proof}

We next prove Corollary~\ref{cor:bilipschitz}.

\begin{restated}{Corollary~\ref{cor:bilipschitz}}
The AP, the CAP, and the BCAP are invariant under bi-Lipschitz equivalence of Banach spaces.
\end{restated}

\begin{proof}
Let $f\colon X\to Y$ be a bi-Lipschitz bijection. After replacing $f$ by $f-f(0)$, we may assume that $f(0)=0$. Its linearization $U=\widehat{f}\colon\F(X)\to\F(Y)$ is a linear isomorphism with inverse $\widehat{f^{-1}}$. Conjugation by $U$ preserves finite rank, compactness, and uniform convergence on compact sets, so the assertions for the AP and the CAP follow from Theorem~\ref{thm:mainA} and Corollary~\ref{cor:mainD}.

Suppose that $X$ has the $\lambda$-bounded CAP. Then $\F(X)$ has the $\lambda$-bounded CAP by Corollary~\ref{cor:mainD}. Let $d=\Lip(f)\Lip(f^{-1})=\norm{U}\norm{U^{-1}}$ be the distortion of $f$. Since $\norm{U\circ T\circ U^{-1}}\leq d\norm{T}$ for every $T\in\mathcal{L}(\F(X))$, conjugation by $U$ shows that $\F(Y)$ has the $(d\lambda)$-bounded CAP, and hence so does $Y$, again by Corollary~\ref{cor:mainD}.
\end{proof}

\begin{example}
Willis \cite[Proposition 4]{Willis} constructed a Banach space $W$ with the $1$-bounded CAP and without the AP. By Corollary~\ref{cor:mainD} with $\lambda=1$, $\F(W)$ also has the $1$-bounded CAP, and by Theorem~\ref{thm:mainA} it fails the AP.
\end{example}

\section{Lipschitz approximation of the identity}\label{sec:gamma}

We first characterize the AP and the CAP of a Banach space $X$ by approximating $\Id_X$ in a topology on $\Lip_0(X,X)$. The proof uses the identification of $\Id_X$ with the barycenter map under linearization. Theorem~\ref{thm:mainA} and Corollary~\ref{cor:mainD} then show that the same two conditions characterize the AP and the CAP of $\F(X)$, respectively.

Let $M$ be a pointed metric space and let $Y$ be a Banach space. On $\Lip_0(M,Y)$ we consider the locally convex topology introduced by Jim\'enez-Vargas \cite[Definition 4.1]{JV}, which we denote by $\tau_\gamma$ as in \cite[Theorem 3.7]{ADGM}. It is generated by the seminorms
\[
p(f)=\sup_{n\in\N}a_n\frac{\norm{f(x_n)-f(y_n)}}{d(x_n,y_n)} \qquad (f\in\Lip_0(M,Y)),
\]
where $(a_n)_{n=1}^\infty$ ranges over all null sequences of positive numbers, and $(x_n)_{n=1}^\infty$ and $(y_n)_{n=1}^\infty$ range over all sequences in $M$ with $x_n\neq y_n$ for every $n\in\N$. Under the identification $f\mapsto L_f$, the topology $\tau_\gamma$ is precisely the topology $\tau_c$ on $\mathcal{L}(\F(M),Y)$. Indeed, each of the seminorms above can be written as
\[
p(f)=\sup_{n\in\N}\norm{L_f(a_nm_{x_n,y_n})},
\]
and the weighted molecules $a_nm_{x_n,y_n}$ form a null sequence in $\F(M)$, so $p$ is dominated by the supremum of $\norm{L_f(\cdot)}$ over a compact subset of $\F(M)$. Conversely, if $M$ has at least two points, then every compact subset of $\F(M)$ is contained in the closed absolutely convex hull of a sequence of this form (Lemma~\ref{lem:JV}), and the supremum of $\norm{L_f(\cdot)}$ over such a hull is equal to $p(f)$. The case $M=\set{0}$ is trivial.

\begin{remark}\label{rem:gamma-linear}
Let $X$ and $Y$ be Banach spaces. The restriction of $\tau_\gamma$ to the subspace $\mathcal{L}(X,Y)$ of $\Lip_0(X,Y)$ is precisely the topology $\tau_c$. Indeed, let $p$ be the seminorm associated with $(a_n)_{n=1}^\infty$, $(x_n)_{n=1}^\infty$ and $(y_n)_{n=1}^\infty$ as above, and put $u_n=(x_n-y_n)/\norm{x_n-y_n}\in S_X$. Then
\[
p(S)=\sup_{n\in\N}\norm{S(a_nu_n)} \qquad (S\in\mathcal{L}(X,Y)),
\]
and $\set{a_nu_n\colon n\in\N}\cup\set{0}$ is a compact subset of $X$. Conversely, every compact set $K\subseteq X$ is contained in the closed convex hull of a null sequence $(z_n)_{n=1}^\infty$ in $X$ \cite[Proposition 1.e.2]{LT}, and we may clearly assume that $z_n\neq0$ for every $n\in\N$. Taking $a_n=\norm{z_n}$, $x_n=z_n$ and $y_n=0$, we obtain a seminorm $p$ as above such that
\[
\sup_{x\in K}\norm{Sx}\leq\sup_{n\in\N}\norm{Sz_n}=p(S) \qquad (S\in\mathcal{L}(X,Y)).
\]
In particular, a net $(T_\alpha)$ in $\mathcal{L}(X,Y)$ converges to $T\in\mathcal{L}(X,Y)$ in $\tau_\gamma$ if and only if it converges to $T$ in $\tau_c$, and no bound on the norms of the operators $T_\alpha$ is needed.
\end{remark}

We write $\Lip_{\Fin}(M,Y)$ for the set of all $f\in\Lip_0(M,Y)$ such that the linear span of $f(M)$ is finite-dimensional, and $\Lip_{\mathcal{K}}(M,Y)$ for the set of all $f\in\Lip_0(M,Y)$ such that $\operatorname{slope}(f)$ is relatively compact in $Y$. We say that a Banach space $X$ has the \emph{Lipschitz approximation property with respect to $\tau_\gamma$} ($\LipAP$, for short) if
\[
\Id_X\in\overline{\Lip_{\Fin}(X,X)}^{\,\tau_\gamma},
\]
and that $X$ has the \emph{Lipschitz compact approximation property with respect to $\tau_\gamma$} ($\LipCAP$, for short) if
\[
\Id_X\in\overline{\Lip_{\mathcal{K}}(X,X)}^{\,\tau_\gamma}.
\]
Explicitly, $X$ has the $\LipAP$ (respectively, the $\LipCAP$) if and only if for every null sequence $(a_n)_{n=1}^\infty$ of positive numbers, all sequences $(x_n)_{n=1}^\infty$ and $(y_n)_{n=1}^\infty$ in $X$ with $x_n\neq y_n$ for every $n\in\N$, and every $\eps>0$, there is $f\in\Lip_{\Fin}(X,X)$ (respectively, $f\in\Lip_{\mathcal{K}}(X,X)$) such that
\[
\sup_{n\in\N}a_n\frac{\norm{f(x_n)-f(y_n)-(x_n-y_n)}}{\norm{x_n-y_n}}<\eps.
\]

\begin{remark}\label{rem:compact-open}
Let us compare these properties with the condition \cite[(1.1)]{JK}, in which $\tau_\gamma$ is replaced by the topology of uniform convergence on compact subsets of $X$. Explicitly, this condition requires that for every compact set $K\subseteq X$ and every $\eps>0$ there is $f\in\Lip_{\Fin}(X,X)$ such that
\[
\sup_{x\in K}\norm{f(x)-x}\leq\eps.
\]
However, this condition is satisfied by every Banach space $X$: this follows from the partition of unity argument in \cite[Proof of Proposition 3.4(iii)]{G20}, applied to $K\cup\set{0}$ for a given compact set $K\subseteq X$, after subtracting from the resulting map its value at $0$.
\end{remark}

The main result of this section reads as follows.

\begin{theorem}\label{thm:gamma-identity}
Let $X$ be a Banach space.
\begin{enumerate}[\rm (a)]
\itemsep0.25em
\item $X$ has the $\LipAP$ if and only if $X$ has the AP.
\item $X$ has the $\LipCAP$ if and only if $X$ has the CAP.
\end{enumerate}
\end{theorem}

\begin{proof}
Throughout the proof, $\mathcal{A}$ stands for either $\Fin$ or $\mathcal{K}$, and, for Banach spaces $E$ and $F$, we write $\Fin(E,F)$ and $\mathcal{K}(E,F)$ for the sets of all finite-rank operators and of all compact operators in $\mathcal{L}(E,F)$, respectively. Let $\beta_X=L_{\Id_X}\colon\F(X)\to X$ be the barycenter map, that is, the unique bounded linear operator such that $\beta_X\circ\delta_X=\Id_X$. Note that $\norm{\beta_X}=1$.

\textbf{Step 1.} By Fact~\ref{fact:Lg-compact}, for every Banach space $Y$, the isometry $f\mapsto L_f$ maps $\Lip_{\mathcal{A}}(X,Y)$ onto $\mathcal{A}(\F(X),Y)$. As $f\mapsto L_f$ is a homeomorphism from $(\Lip_0(X,X),\tau_\gamma)$ onto $(\mathcal{L}(\F(X),X),\tau_c)$ which maps $\Id_X$ to $\beta_X$, we conclude that $X$ has the $\LipAP$ (respectively, the $\LipCAP$) if and only if
\begin{equation}\label{eq:beta-closure}
\beta_X\in\overline{\mathcal{A}(\F(X),X)}^{\,\tau_c}
\end{equation}
with $\mathcal{A}=\Fin$ (respectively, $\mathcal{A}=\mathcal{K}$).

\textbf{Step 2.} By \cite[Corollary 3.6(a)]{JK} for $\mathcal{A}=\Fin$ and \cite[Remark 3.8]{JK} for $\mathcal{A}=\mathcal{K}$, the space $X$ has the AP (respectively, the CAP) if and only if
\begin{equation}\label{eq:JK-condition}
T\circ\beta_X\in\overline{\mathcal{A}(\F(X),Y)}^{\,\tau_c} \quad \text{for every Banach space } Y \text{ and every } T\in\mathcal{L}(X,Y).
\end{equation}
Taking $Y=X$ and $T=\Id_X$, we see that \eqref{eq:JK-condition} implies \eqref{eq:beta-closure}. Conversely, suppose that \eqref{eq:beta-closure} holds, and let $(R_\alpha)$ be a net in $\mathcal{A}(\F(X),X)$ converging to $\beta_X$ in $\tau_c$. Given a Banach space $Y$ and $T\in\mathcal{L}(X,Y)$, each $T\circ R_\alpha$ belongs to $\mathcal{A}(\F(X),Y)$ and, for every compact set $K\subseteq\F(X)$,
\[
\sup_{\mu\in K}\norm{(T\circ R_\alpha)\mu-(T\circ\beta_X)\mu}\leq\norm{T}\sup_{\mu\in K}\norm{R_\alpha\mu-\beta_X\mu}\to0.
\]
Hence \eqref{eq:JK-condition} holds, and this proves (a) and (b).
\end{proof}

Combining Theorem~\ref{thm:gamma-identity} with Theorem~\ref{thm:mainA} and Corollary~\ref{cor:mainD}, we see that $\F(X)$ has the AP (respectively, the CAP) if and only if $X$ has the $\LipAP$ (respectively, the $\LipCAP$).

We finish with the bounded counterpart of Theorem~\ref{thm:gamma-identity}. In this case, the only new ingredient is the following observation.

\begin{lemma}\label{lem:gamma-bounded}
Let $M$ be a pointed metric space and let $Y$ be a Banach space. On every bounded subset of $\Lip_0(M,Y)$, the topology $\tau_\gamma$ coincides with the topology of uniform convergence on compact subsets of $M$.
\end{lemma}

\begin{proof}
Let $C>0$, let $(f_\alpha)$ be a net in $\Lip_0(M,Y)$ with $\Lip(f_\alpha)\leq C$ for every $\alpha$, and let $f\in\Lip_0(M,Y)$ with $\Lip(f)\leq C$. Suppose first that $f_\alpha\to f$ in $\tau_\gamma$, that is, $L_{f_\alpha}\to L_f$ in $\tau_c$. If $K\subseteq M$ is compact, then $\delta_M(K)$ is a compact subset of $\F(M)$, and therefore
\[
\sup_{x\in K}\norm{f_\alpha(x)-f(x)}=\sup_{x\in K}\norm{L_{f_\alpha}\delta_M(x)-L_f\delta_M(x)}\to0.
\]
Conversely, suppose that $f_\alpha\to f$ uniformly on compact subsets of $M$; in fact, pointwise convergence on $M$ suffices. Let $p$ be the seminorm associated with $(a_n)_{n=1}^\infty$, $(x_n)_{n=1}^\infty$ and $(y_n)_{n=1}^\infty$, and let $\eps>0$. Choose $N\in\N$ such that $2C\sup_{n>N}a_n\leq\eps$. Since $\Lip(f_\alpha-f)\leq2C$, we have
\[
p(f_\alpha-f)\leq\max\set{\max_{1\leq n\leq N}a_n\frac{\norm{(f_\alpha-f)(x_n)}+\norm{(f_\alpha-f)(y_n)}}{d(x_n,y_n)},\ \eps},
\]
and the first term tends to $0$. Hence $p(f_\alpha-f)\to0$.
\end{proof}

\begin{corollary}\label{cor:gamma-bounded}
Let $X$ be a Banach space and let $\lambda\geq1$.
\begin{enumerate}[\rm (a)]
\itemsep0.25em
\item $X$ has the $\lambda$-BAP if and only if
\[
\Id_X\in\overline{\set{f\in\Lip_{\Fin}(X,X)\colon\Lip(f)\leq\lambda}}^{\,\tau_\gamma}.
\]
\item $X$ has the $\lambda$-bounded CAP if and only if
\[
\Id_X\in\overline{\set{f\in\Lip_{\mathcal{K}}(X,X)\colon\Lip(f)\leq\lambda}}^{\,\tau_\gamma}.
\]
\end{enumerate}
\end{corollary}

\begin{proof}
By Lemma~\ref{lem:gamma-bounded}, the $\tau_\gamma$-closures in (a) and (b) coincide with the closures of the same sets with respect to the topology of uniform convergence on compact subsets of $X$. Hence (a) follows from \cite[Theorem 5.3]{GK}, and (b) follows from \cite[Corollary 3.6]{Kim}.
\end{proof}

\section*{Acknowledgments}
The author is grateful to Ram\'on J. Aliaga, who pointed out to him some time ago that the partition of unity argument of \cite{G20} yields the observation in Remark~\ref{rem:compact-open}. 

The author was supported by the research fund of Hanyang University (HY-202500000003346) and by the National Research
Foundation of Korea (NRF) grant funded by the Korean government (MSIT) (RS-2026-25599117).

\section*{Declaration of AI use}
During the course of this work, the author used Codex (OpenAI) and Claude (Anthropic) to assist in developing and refining mathematical ideas, reviewing mathematical arguments, and preparing the manuscript, including English-language editing and LaTeX preparation. In particular, these tools suggested the example in Remark~\ref{rem:linearity}, contributed to the extension of Theorem~\ref{thm:mainC} from compact linear operators to Lipschitz maps on pointed metric spaces, and pointed out the connection with the work of Johanis \cite{Johanis} discussed in Remark~\ref{rem:Johanis}. All mathematical content was verified by the author, who takes full responsibility for the results and the final content of the paper.

\end{document}